\documentclass[11pt]{amsart}
\usepackage[margin=1.15in]{geometry}
\usepackage{amssymb,graphicx,verbatim,upquote}
\usepackage[hidelinks]{hyperref}

\newtheorem{theorem}{Theorem}[section]
\newtheorem{lemma}[theorem]{Lemma}
\newtheorem{proposition}[theorem]{Proposition}
\newtheorem{corollary}[theorem]{Corollary}
\theoremstyle{definition}
\newtheorem{question}[theorem]{Question}
\newtheorem{remark}[theorem]{Remark}
\theoremstyle{plain}
\newtheorem*{restatedapprox}{Theorem \ref{thm:approx}}
\newtheorem*{restatedparity}{Theorem \ref{thm:parity}}
\newcommand{\C}{\mathbb C}
\newcommand{\R}{\mathbb R}
\newcommand{\Q}{\mathbb Q}
\newcommand{\Z}{\mathbb Z}

\title[Defining the real line]{Defining the real line by the zeros of\\
a differentially algebraic entire function}
\author{Matthew Frank}
\date{December 28, 2026}

\begin{document}

\begin{abstract}
We study the entire function $F$ of two variables determined by the
linear equation
$F_{zz}=(1+x^2)(4F_x-z^2F)+xF$ with $F(x,0)=0$ and $F_z(x,0)=1$, from
the point of view of definability over the complex field. $F$ is
differentially algebraic and closely related to Weierstrass's sigma function;
we call it the lattice sine. For each $x$ the zeros
of $F(x,\cdot)$ form a discrete subgroup of $\C$, and every rank-two
lattice occurs up to scaling.

We deduce two parameter-free definitions
of the real line from the zero set of $F$. One uses $F$ only once, along with a
predicate for the integers, and becomes
universal in infinitary logic; the other is
universal in first-order logic. The function, its zero set, and the pair
of predicates for the reals and the integers are interdefinable, so $F$
is definable in the complex exponential field if and only if the real
line is. Values of $F$ define complex exponentiation existentially, but no
term built from $\exp$ or other Liouvillian
functions of one variable gives $F$.
\end{abstract}

\maketitle

\section{Introduction}

Zilber's quasiminimality conjecture \cite{zil97,zil05} (see
\cite{kir23}) predicts that every subset of $\C$ definable with
parameters in the complex exponential field is countable or
cocountable. In particular, the real line should not be definable there.
One can ask which other entire functions define the real line over the
complex field. Here we give an example with a simple differential
equation and with zeros that can be drawn.

Let $F(x,z)$, the \emph{lattice sine}, be the entire function on $\C^2$
determined by
\begin{equation*}
F_{zz}=(1+x^2)(4F_x-z^2F)+xF,\qquad F(x,0)=0,\quad F_z(x,0)=1.
\tag{PDE for $F$}
\end{equation*}

This function exists and is unique (Proposition~\ref{prop:entire}), and
it is differentially algebraic (Corollary~\ref{cor:diffalg}). We give
two definitions of the real line from its zeros.

\begin{restatedapprox}[Definition by approximation]
For every $r\in\C$, with $\Z^*=\Z\setminus\{0\}$,
\begin{flalign*}
\qquad r\in\R\iff{}&\forall x,\mu\in\C\;\exists m\in\Z\;\exists n\in\Z^*\;
\bigl(F(x,\mu(m+rn))\ne0\,\lor\,\mu(m+rn)=0\bigr).&&
\end{flalign*}
\end{restatedapprox}

\begin{restatedparity}[Definition by parity]
For every $r\in\C$,
\begin{flalign*}
\qquad r\in\R\iff\forall x,\mu\in\C\;\bigl(&F(x,2\mu)=F(x,2r\mu)=0&&\\
&\Rightarrow F(x,\mu)F(x,r\mu)F(x,\mu+r\mu)=0\bigr).&&
\end{flalign*}
\end{restatedparity}

\begin{figure}[p]
\centering
\includegraphics[scale=.85]{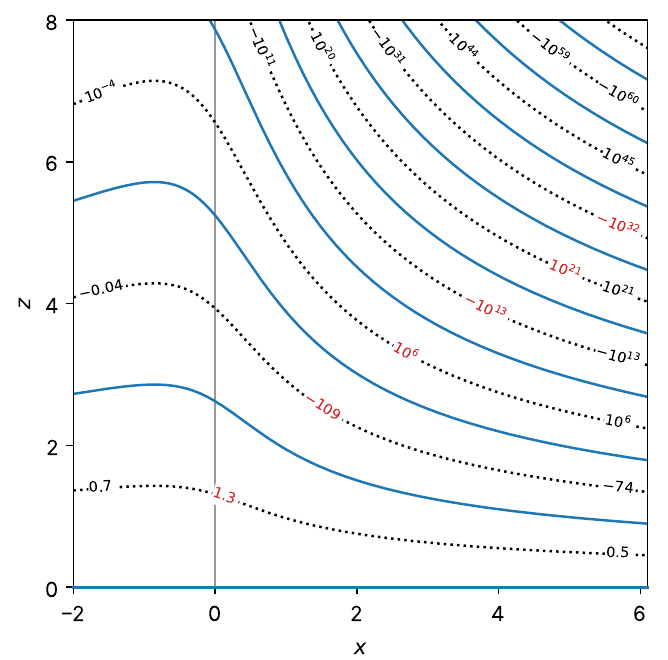}
\caption{Real zeros of the lattice sine $F(x,z)$ (solid blue) and the
additional zeros of
$F(x,2z)$ (dotted), for $z\ge0$; $F$ is odd in $z$. The solid curves are
$z=n\,\omega(x)$ and the dotted curves are $z=(n+\frac12)\,\omega(x)$,
for integers $n\ge0$, with $\omega(x)$ as in Proposition~\ref{prop:real}.
The gray line is $x=0$. Labels give rounded values of $F$ along the dotted
curves, with extrema in red.}
\label{fig:curves}
\end{figure}
\begin{figure}[p]
\centering
\includegraphics[width=\linewidth]{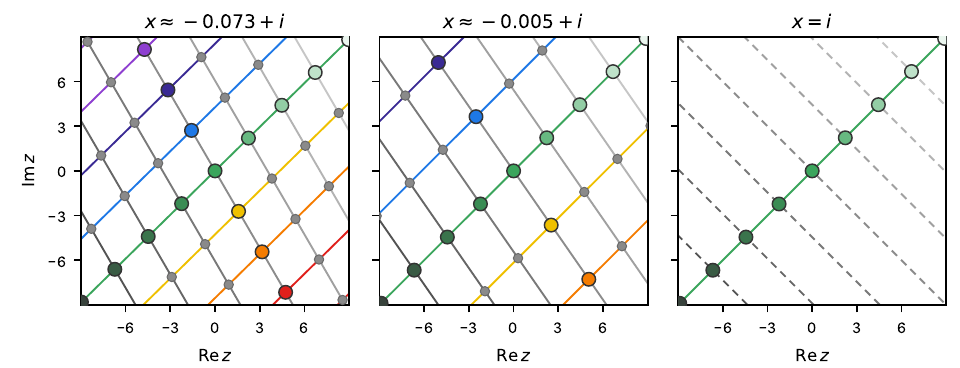}
\caption{The complex zeros $m\gamma+n\delta$, with $m\equiv n\pmod2$, of
$F(x,\cdot)$ for $x\approx-0.073+i$, $x\approx-0.005+i$ and $i$, with
$\gamma$ and $\delta$ as in Proposition~\ref{prop:periods}. Shades along the
diagonal $n=0$ give $m$. Colors, also on the lines of constant $n$, give
$n=-3,\dots,3$, which does not change if $\delta$ is replaced by
$\delta+2k\gamma$. The left lattice is rhombic (see
after Proposition~\ref{prop:sigma}). As $x\to i$ along
$\operatorname{Im}x=1$, the zeros with $n=0$ converge to the multiples of
$\pi e^{i\pi/4}$, all others leave every bounded set, and the dashed lines
show the limiting direction of $\delta$.}
\label{fig:lattices}
\end{figure}

\emph{The definitions.} Neither definition has parameters, and both use only the
zero set of $F$
and the field operations, with the integers as a predicate in the first.
The first uses $F$ only once. In the infinitary logic
$L_{\omega_1\omega}$ it becomes universal and needs no predicate for the
integers, since the integer quantifiers can be replaced by a
countable disjunction. The second is universal in first-order logic,
with no predicate for the integers.

Both definitions rest on two facts: for each $x$ the zeros of
$F(x,\cdot)$ form a discrete subgroup of $\C$
(Proposition~\ref{prop:group}), and up to scaling every rank-two lattice
occurs for some $x$ (Proposition~\ref{prop:lattice}). Each has a short
direct proof from three identities between $F$ and the \emph{lattice
cosine} $G$, the solution of the same equation with $G(x,0)=1$ and
$G_z(x,0)=0$ (Lemmas~\ref{lem:identities} and~\ref{lem:quartic}). The
first two identities determine the coefficients of the PDE.

\smallskip
\emph{Figures.} Figure~\ref{fig:curves} shows the zeros of $F$ and some of its
values for
real $x$ and $z$, and Figure~\ref{fig:lattices} shows its complex zeros for
three values of $x$. The
real zeros lie on the curves $z=n\,\omega(x)$, where $\omega(x)$ is given
by an integral (Proposition~\ref{prop:real}). They are the real points of
the rectangular lattice $\omega(x)\Z+i\,\omega(-x)\Z$ of all zeros of
$F(x,\cdot)$. For $x=\pm i$ the PDE for $F$ reduces to
$F_{zz}=xF$, and $F(x,\cdot)$ is a rescaled
sine: $tF(-t^2,z)=\sin(tz)$ when $t^4=-1$
(Proposition~\ref{prop:cyclic}). This is the reason for
calling $F$ the lattice sine. Its zeros then form a cyclic group, as in
Figure~\ref{fig:lattices}.

\smallskip
\emph{Relation to $\sigma$ and $\wp$.} The lattice sine satisfies a
simpler differential equation than Weierstrass's sigma function, and this
makes possible a short development that uses only entire functions and
their power series. Such a development suits questions of
quasiminimality, which concern expansions of $\C$ by entire functions,
while the classical theory relies on meromorphic functions such as
$\wp$. Here the analogue of $\wp$, which is $G^2/F^2$, appears only from
Section~\ref{sec:zeros} on. Up to elementary factors, $F$ is the
restriction of $\sigma$ to a one-parameter family of invariants
(Proposition~\ref{prop:sigma}), and it is also a function that
Weierstrass introduced in 1840 \cite[p.~925]{bottazzini} and that Gauss
had used earlier (Remark~\ref{rem:gauss}). Although one could instead
begin with $\sigma$ as an entire function of three variables
(Remark~\ref{rem:sigma}), $F$ has only two variables and a simpler PDE.

\smallskip
\emph{Definability and terms.} Section~\ref{sec:logic} places these definitions
among others. The
function $F$, its zero set, and the pair of predicates for $\R$ and $\Z$
are interdefinable (Theorem~\ref{thm:interdef}), so $F$ is definable in
the complex exponential field if and only if $\R$ is. Values of $F$
define exponentiation by an explicit term with one parameter
(Proposition~\ref{prop:exp}). The three familiar number systems are
definable from $F$ existentially or universally as follows:
$$\begin{array}{lcc}
&\text{existentially}&\text{universally}\\ \hline
\R&\text{no (\ref{prop:existential})}&\text{yes (\ref{thm:parity})}\\
\Q&\text{yes (\ref{cor:qz})}&\text{no (\ref{cor:rationals})}\\
\Z&\text{yes (\ref{cor:qz})}&\text{yes (\ref{thm:integers})}
\end{array}$$
The positive entries need no parameters, and the negative ones hold even
with parameters and with any further entire functions. Finally, $F$ is
not given by any term built from $\exp$ and other Liouvillian entire
functions of one variable (Theorem~\ref{thm:terms}). These include the
error function and many Mittag-Leffler functions, some of them, such as
$\sin\sqrt t/\sqrt t$, definable from $\exp$.

\smallskip
\emph{Related work.} That an expansion of $\C$ by a bivariate entire function
need not be
quasiminimal goes back to Zilber \cite{zil97}, by way of
Fatou--Bieberbach domains (see also \cite{wil24}). In \cite{fra26} we
made this explicit, defining the real line from a Fatou--Bieberbach map
by means of a bounded set and a predicate for the integers. The function
there comes from the dynamics of a polynomial automorphism. The function and
methods here are different, and the papers are independent.

Over the real field, Hieronymi \cite{hie26} proved that every
transcendental entire function defines the integers. Over the complex
field, the zero sets of unary entire functions never define the real line
(Proposition~\ref{prop:unary}), and for unary functions themselves
Dembner \cite{dem26} proved that quasiminimality can fail, while
Dmitrieva \cite{dmi25} proved it for a generic entire function in
Zilber's sense.

\smallskip
\emph{Questions.} We end with two questions: is $F$ definable in the complex
exponential field, and is there a differentially algebraic unary entire
function that defines the real line over the complex field?

\section{Defining the real line}\label{sec:defining}

\begin{proposition}[Existence, growth, and symmetry of $F$ and $G$]
\label{prop:entire}
There is a unique entire function $F$ satisfying the PDE for $F$, and a
unique entire function $G$ on $\C^2$ satisfying
\begin{equation*}
G_{zz}=(1+x^2)(4G_x-z^2G)+xG,\qquad G(x,0)=1,\quad G_z(x,0)=0.
\tag{PDE for $G$}
\end{equation*}
The function $F$ is odd in $z$, $G$ is even in $z$, their Taylor
coefficients are rational, and
\begin{gather*}
|F(x,z)|\le|z|\exp\bigl(3\max(1,|x|)\,|z|^2\bigr),\tag{growth bound}\\
F(x,iz)=iF(-x,z),\qquad G(x,iz)=G(-x,z).\tag{symmetry}
\end{gather*}
\end{proposition}

\begin{proof}
For a power series $\sum_j a_j(x)z^j$, the PDE for $F$ says that
$$j(j-1)a_j=(1+x^2)(4a_{j-2}'-a_{j-4})+xa_{j-2},$$
with $a_j=0$ for $j<0$. With $a_0=0$ and $a_1=1$ this determines every
coefficient. Those of even index vanish, and $f_k=a_{2k+1}$ satisfies
$f_0=1$, $f_{-1}=0$ and
\begin{equation*}
2k(2k+1)f_k=(1+x^2)(4f'_{k-1}-f_{k-2})+xf_{k-1},\qquad k\ge1.
\tag{recurrence for $f_k$}
\end{equation*}
Thus $f_k$ is a polynomial with rational coefficients and degree at most
$k$. Let $M_k$ be the sum of the absolute values of its coefficients.
Then
\begin{equation*}
2k(2k+1)M_k\le(8k-7)M_{k-1}+2M_{k-2},
\tag{estimate for $M_k$}
\end{equation*}
and induction gives $M_k\le3^k/k!$. Hence
$|f_k(x)|\le(3\max(1,|x|))^k/k!$, so the series converges to an entire
function with the stated bound. With $a_0=1$ and $a_1=0$ the same
recurrence gives $G$: its coefficients of odd index vanish, and the
estimate for $M_k$ holds with $2k(2k-1)$ on the left. The functions
$-iF(-x,iz)$ and $G(-x,iz)$ satisfy the same equations
and initial conditions as $F(x,z)$ and $G(x,z)$, so uniqueness gives the
symmetry.
\end{proof}

The first terms are $F=z+\frac x6z^3-\frac{x^2+2}{120}z^5+\cdots$ and
$G=1+\frac x2z^2+\cdots$. We call $G$ the lattice cosine. For a function
or power series $f$ in $z$ let $D(f)=f_z^2-ff_{zz}$. Then
$$D(fg)=f^2D(g)+g^2D(f),\qquad D(e^hf)=e^{2h}\bigl(D(f)-h_{zz}f^2\bigr).$$
Both follow from $D(f)=-f^2(\log f)_{zz}$ where $f\ne0$.
At $x=\pm i$ the PDEs reduce to $v_{zz}=xv$. So if $x=-t^2$ with $t^4=-1$,
then $F=\sin(tz)/t$ and $G=\cos tz$, and $\sin^2+\cos^2=1$ says that
\begin{gather*}
D(F)+xF^2=G^2,\tag{identity for $F$}\\
D(G)+xG^2=-F^2.\tag{identity for $G$}
\end{gather*}
We show that these identities hold for all $x$, and that they determine the
PDE. For this we solve them by a power series $u$, which stands for the
quotient of $F$ and $G$.

\begin{lemma}[Series for $u$]\label{lem:unique}
There is exactly one formal power series $u$ in $z$ with
\begin{equation*}
(u')^2=1-2xu^2-u^4,\qquad u(0)=0,\quad u'(0)=1.
\tag{quartic for $u$}
\end{equation*}
It is odd, its coefficients are polynomials in $x$ with rational
coefficients, and $u=z-\frac x3z^3+\cdots$. It is also the only series of
this form with $D(u)=1+u^4$. Here $x$ may be a variable or a complex
number.
\end{lemma}

\begin{proof}
The equation is equivalent to $u'=\sqrt{1-2xu^2-u^4}$ with $u(0)=0$,
where the square root has constant term $1$. This first-order equation
determines the coefficients of $u$ recursively, and $-u(-z)$ is also a
solution, so $u$ is odd. The quartic for $u$ gives $u''=-2u(x+u^2)$, and
hence $D(u)=1+u^4$. Conversely, if $w=z-\frac x3z^3+\cdots$ and
$D(w)=1+w^4$, then
$$\left(\frac{(w')^2-1+w^4}{w^2}\right)'
=\frac{2w'\bigl(1+w^4-D(w)\bigr)}{w^3}=0.$$
The constant is $-2x$, so $w$ satisfies the quartic for $u$, and $w=u$.
\end{proof}

\begin{lemma}[Identities and the PDE]\label{lem:identities}
Let $p_1$ and $p_2$ be entire functions on $\C^2$, and let $A$ and $B$ be
the power series solutions in $z$ of
$$v_{zz}=p_1v_x+p_2v$$
with the initial conditions of $F$ and $G$. Then
$$D(A)+xA^2=B^2,\qquad D(B)+xB^2=-A^2$$
if and only if $p_1=4(1+x^2)$ and $p_2=x-(1+x^2)z^2$, that is, if and only
if $A=F$ and $B=G$. Moreover, $F=uG$ as power series in $z$.
\end{lemma}

\begin{proof}
We work with power series in $z$, and primes denote derivatives in $z$. Let
$h$ be the even series with $h(0)=0$ and $h''=x+u^2$. Any two series of the
form $z+\frac x6z^3+\cdots$ and $1+\frac x2z^2+\cdots$ can be written as
$we^k$ and $e^k$ with $k(0)=0$ and $w=z-\frac x3z^3+\cdots$. By the product
rule for $D$ they satisfy the two identities if and only if $k''=x+w^2$
and $D(w)=1+w^4$. By Lemma~\ref{lem:unique} this means that $w=u$ and
$k=h$.

Either condition in the lemma gives $p_2(x,0)=x$, the first by the second
identity at $z=0$. Then $A=z+\frac x6z^3+\cdots$ and
$B=1+\frac x2z^2+\cdots$. So the identities hold if and only if $A=ue^h$
and $B=e^h$, that is, if and only if $ue^h$ and $e^h$ satisfy the equation
for $v$. Since $h''=x+u^2$, this means that
$$u''+2h'u'=p_1u_x,\qquad x+u^2+h'^2=p_1h_x+p_2.$$
As $u_x=-\frac13z^3+\cdots\ne0$, these conditions determine $p_1$ and
$p_2$. It remains to show that
\begin{align*}
u''+2h'u'&=4(1+x^2)u_x,\tag{equation for $u_x$}\\
u^2+h'^2&=4(1+x^2)h_x-(1+x^2)z^2.\tag{equation for $h_x$}
\end{align*}

Since $h''=x+u^2$, the quartic for $u$ says that
\begin{equation*}
u'^2+h''^2=1+x^2.\tag{$*$}
\end{equation*}
Its derivatives in $z$ and $x$ give $u''=-2uh''$ and
$u'u_x'+2uh''u_x=-u^2$. The equation for $u_x$ says that
$h'u'-uh''=2(1+x^2)u_x$, so we study the left side. Let $V=h'u'-uh''$. Since
$h'''=2uu'$, we have $V'=-2uh'h''-2u^2u'$, and
$(*)$ gives
$$u'V'+2uh''V=-2u^2(u'^2+h''^2)=-2(1+x^2)u^2.$$
So $V$ and $2(1+x^2)u_x$ satisfy the same first-order linear equation. Both
vanish at $0$, so $V=2(1+x^2)u_x$. As $2V=u''+2h'u'$, this is the equation
for $u_x$. By $(*)$ again,
$$(u^2+h'^2)''=2(1+x^2)+4uV=2(1+x^2)(1+4uu_x).$$
Since $h_x''=1+2uu_x$, this is also the second derivative of
$4(1+x^2)h_x-(1+x^2)z^2$. Both series are even and vanish at $0$, which
gives the equation for $h_x$.

For these $p_1$ and $p_2$ we have $A=F$ and $B=G$ by
Proposition~\ref{prop:entire}, so $F=ue^h=uG$.
\end{proof}

So the identities for $F$ and $G$ hold for all $x$, as identities of power
series and hence of entire functions. The factor $1+x^2$ in the PDE comes
from $(*)$, and it vanishes where $F$ and $G$ are the sine and cosine above.

\begin{lemma}[Quartic identity]\label{lem:quartic}
For all $x,z\in\C$,
\begin{equation*}
(F_zG-FG_z)^2=G^4-2xF^2G^2-F^4.\tag{quartic identity}
\end{equation*}
\end{lemma}

\begin{proof}
Since $F=uG$ as power series in $z$, we have $F_zG-FG_z=u_zG^2$, and the
quartic for $u$ gives the identity as one of power series, hence of entire
functions.
\end{proof}

For $x\in\C$ let $\Lambda_x=\{z\in\C:F(x,z)=0\}$.

\begin{proposition}[Group of zeros]\label{prop:group}
For every $x\in\C$ the set $\Lambda_x$ is a discrete subgroup of $\C$.
The zeros of $F(x,\cdot)$ and $G(x,\cdot)$ are simple and disjoint,
and for each $w\in\Lambda_x$ there is $\eta=\pm1$ with
$$F(x,z+w)\,G(x,z)=\eta\,F(x,z)\,G(x,z+w).$$
\end{proposition}

\begin{proof}
Let $x\in\C$. We abbreviate $F(x,\cdot)$ and $G(x,\cdot)$ to $F$ and $G$.
At a zero of order $m\ge1$ of a function $f$, the order of vanishing of
$D(f)$ is $2m-2$. At a common zero of $F$ and $G$, of orders $m$ and $n$,
the two identities would give $2m-2=2n$ and $2n-2=2m$, which is impossible.
So $F$ and $G$ have no common zeros, and then the identities show that all
their zeros are simple and that $G(w)^2=F'(w)^2$ at each zero $w$ of $F$.
Let $\eta=G(w)/F'(w)$, so that $\eta^2=1$. By the quartic
identity, the power series of $\eta F(z+w)/G(z+w)$ at $z=0$
satisfies the quartic for $u$ with the same initial values, so it
equals $u$ by Lemma~\ref{lem:unique}. Since $F=uG$ as power series, this
gives the displayed identity near $0$, hence everywhere. Since $F$ and
$G$ have no common zeros, $F(z+w)=0$ if and only if $F(z)=0$. Thus
$\Lambda_x$ is a subgroup, and it is discrete since $F_z(x,0)=1$.
\end{proof}

To find an $x$ for a given lattice, we start from a product $S$ with the
given zeros and read off $x$ from its Taylor coefficients.

\begin{proposition}[Realization of lattices]\label{prop:lattice}
For every rank-two lattice $\Lambda\subset\C$ there are $x\in\C$ and
$\alpha\ne0$ with $\Lambda_x=\alpha\Lambda$.
\end{proposition}

\begin{proof}
Up to scaling, $\Lambda=\Z+\tau\Z$ with $\operatorname{Im}\tau>0$. Let
$Q=e^{2\pi i\tau}$ and
$$S(z)=\sin(\pi z)\prod_{n\ge1}\bigl(1-Q^ne^{2\pi iz}\bigr)
\bigl(1-Q^ne^{-2\pi iz}\bigr).$$
Since $|Q|<1$, $S$ is entire and odd,
with simple zeros exactly on $\Lambda$, and replacing $z$ by $z+1$ or
$z+\tau$ in the product gives
$$S(z+1)=-S(z),\qquad S(z+\tau)=-e^{-\pi i\tau-2\pi iz}S(z).$$
By the product rule for $D$, the functions $S(z)^2$, $S(z+\frac12)^2$ and
$D(S)(z)$ are entire solutions of
$$\varphi(z+1)=\varphi(z),\qquad
\varphi(z+\tau)=Q^{-1}e^{-4\pi iz}\varphi(z).$$
If $\varphi=\sum_nc_ne^{2\pi inz}$, this says that
$c_{n+2}=Q^{n+1}c_n$, so the solutions form a space of dimension at most
two. Since $S$ vanishes at $0$ but not at $\frac12$, the functions $S(z)^2$ and
$S(z+\frac12)^2$ are a basis.

For $\alpha\ne0$ let
$$f(z)=\alpha S(z/\alpha)/S'(0),\qquad
g(z)=S(z/\alpha+\tfrac12)/S(\tfrac12),$$
so that $f'(0)=g(0)=1$. Then $D(f)$ is a linear combination of $f^2$ and
$g^2$, and its value at $0$ shows that the coefficient of $g^2$ is $1$. So
for some $b\in\C$
$$D(f)+bf^2=g^2,\qquad
D(g)+bg^2=\Bigl(\frac{S'(0)}{\alpha S(\frac12)}\Bigr)^4f^2,$$
where the second identity follows from the first by replacing $z$ by
$z+\alpha/2$. We choose $\alpha$ so that the coefficient of $f^2$ in it is
$-1$. Also $g$ is even, since $S(z+1)=-S(z)$, and $b=g''(0)$.

Let $w=f/g$ as a power series in $z$. Since $w$ is odd with $w'(0)=1$, it
has the form $z-\frac x3z^3+\cdots$, where $x=(3b-f'''(0))/2$. By the
product rule for $D$ the two identities give $D(w)=1+w^4$, so $w$ is the
series $u$ for this $x$ by Lemma~\ref{lem:unique}. Now the identities for
$g$ and for $G$ give $(\log g)''=b+u^2$ and $(\log G)''=x+u^2$, and both
functions are even with value $1$ at $0$, so
$$G(x,z)=e^{(x-b)z^2/2}g(z),\qquad F(x,z)=e^{(x-b)z^2/2}f(z),$$
as $F=uG$. Hence $\Lambda_x=\alpha\Lambda$.
\end{proof}

\begin{corollary}[Differential algebraicity]\label{cor:diffalg}
All partial derivatives of $F$ and $G$ lie in a field of transcendence
degree at most three over $\Q(x,z)$. In particular, $F$ and $G$ are
differentially algebraic in each variable.
\end{corollary}

\begin{proof}
Let $L=\Q(x,z,F,G,F_z,G_z)$. By the quartic identity, the derivative
$G_z$ is algebraic over $\Q(x,z,F,G,F_z)$, so the transcendence degree
of $L$ over $\Q(x,z)$
is at most three. The identities for $F$ and $G$ give
$F_{zz},G_{zz}\in L$, so $\partial_zL\subset L$. The PDEs for $F$ and $G$
give $F_x,G_x\in L$, and hence $\partial_xL\subset L$.
\end{proof}

The definitions of the real line below use only the statements of
Propositions~\ref{prop:group} and~\ref{prop:lattice}.

For $x\in\C$ and $\mu\ne0$, let
$$\Lambda_{x,\mu}=\{t\in\C:F(x,\mu t)=0\}=\mu^{-1}\Lambda_x.$$
This is a discrete subgroup of $\C$ by Proposition~\ref{prop:group}, and
by Proposition~\ref{prop:lattice} every rank-two lattice is of this
form.

If $r$ is real, then the numbers $m+rn$ with $m,n\in\Z$ and $n\ne0$ come
arbitrarily close to $0$; if $r$ is nonreal, then they are nonzero
points of a lattice. This gives the first definition.

\begin{theorem}[Definition by approximation]\label{thm:approx}
For every $r\in\C$,
\begin{flalign*}
\qquad r\in\R\iff{}&\forall x,\mu\in\C\;\exists m\in\Z\;
\exists n\in\Z\setminus\{0\}\;
\bigl(F(x,\mu(m+rn))\ne0\,\lor\,\mu(m+rn)=0\bigr).&&
\end{flalign*}
\end{theorem}

\begin{proof}
If $r$ is real, then by Dirichlet approximation there are integers $m,n$
with $n\ne0$ and $|m+rn|$ arbitrarily small. Since $0$ is an isolated
zero of $F(x,\cdot)$, some such pair satisfies the condition for $x$ and
$\mu$. If $r$ is nonreal, there are $x$ and $\mu\ne0$ with
$\Lambda_{x,\mu}=\Z+r\Z$. Every $m+rn$ with $n\ne0$ is then nonzero and
lies in $\Lambda_{x,\mu}$, so the condition fails for this $x$ and $\mu$.
\end{proof}

In $L_{\omega_1\omega}$ the quantifiers over $m$ and $n$ become a
countable disjunction, in which each $m+rn$ is a term in $r$. The result
is a universal definition in $(\C;+,\cdot,F)$, without a predicate for
$\Z$.

\begin{figure}[t]
\centering
\includegraphics[width=\linewidth]{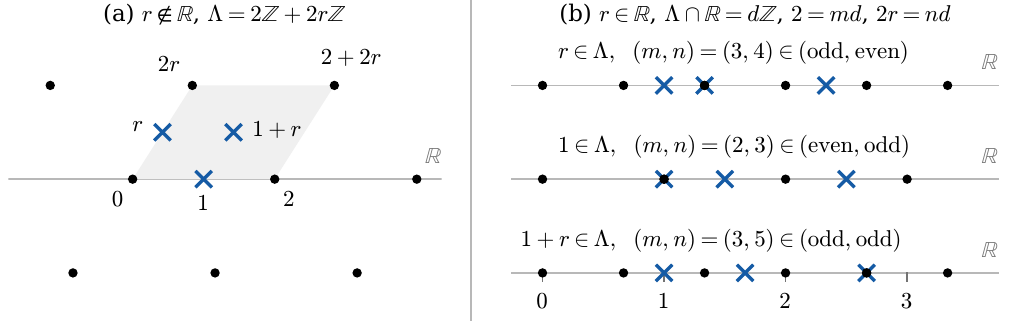}
\caption{The parity argument, for the group
$\Lambda=\{t:F(x,\mu t)=0\}$ with $\mu\ne0$. Dots are points of
$\Lambda$, and crosses mark $1$, $r$ and $1+r$. (a)~For nonreal $r$, some
$x$ and $\mu$ give $\Lambda=2\Z+2r\Z$, which contains $2$ and $2r$ but
none of the three. (b)~For real $r$, if $\Lambda$ contains $2$ and $2r$,
then at least one of $m$, $n$, $m+n$ is even, so $\Lambda$ contains at
least one of the three. The rows show $r=4/3$, $3/2$ and $5/3$, with
crosses at $1$, $r$, $1+r$ from left to right. Only $\Lambda\cap\R$ is
shown.}
\label{fig:parity}
\end{figure}

For real $r$, the group $\Z+r\Z$ is discrete exactly when $r$ is
rational. If $r=p/q$ in lowest terms, it is
$\frac1q\Z=\Lambda_{i,q\lambda}$, the set of zeros $t$ of $F(i,q\lambda t)$,
where $\lambda=\pi e^{i\pi/4}$ (Proposition~\ref{prop:cyclic}). If $r$ is
irrational, the group $\Z+r\Z$ contains nonzero numbers arbitrarily close
to $0$, so no $\Lambda_{x,\mu}$ contains both $1$ and $r$. The parity
argument in Figure~\ref{fig:parity} uses this contrast between rational and
irrational $r$ to give a definition that is universal in first-order logic.

\begin{theorem}[Definition by parity]\label{thm:parity}
For every $r\in\C$,
\begin{flalign*}
\qquad r\in\R\iff\forall x,\mu\in\C\;\bigl(&F(x,2\mu)=F(x,2r\mu)=0&&\\
&\Rightarrow F(x,\mu)F(x,r\mu)F(x,(1+r)\mu)=0\bigr).&&
\end{flalign*}
\end{theorem}

\begin{proof}
The implication holds when $\mu=0$, since $F(x,0)=0$. For $\mu\ne0$ it
says that if $\Lambda=\Lambda_{x,\mu}$ contains $2$ and $2r$, then it
contains at least one of $1$, $r$ and $1+r$.

If $r$ is real and $\Lambda$ contains $2$ and $2r$, then
$\Lambda\cap\R=d\Z$ for some $d>0$, so $2=md$ and $2r=nd$ for integers
$m,n$. At least one of $m$, $n$ and $m+n$ is even, so at least one of
$1$, $r$ and $1+r$ is in $\Lambda$.

If $r$ is nonreal, then $2\Z+2r\Z$ is a rank-two lattice that contains
$2$ and $2r$ but none of $1$, $r$ and $1+r$. It is $\Lambda_{x,\mu}$ for
some $x$ and $\mu$, for which the implication fails.
\end{proof}

The proof uses only that the groups $\Lambda_{x,\mu}$ are discrete and
include every rank-two lattice, so it shows the following.

\begin{proposition}[Parity in families of groups]\label{prop:family}
Let $\mathcal L$ be a family of discrete subgroups of $\C$ that includes
every rank-two lattice. Then $r\in\C$ is real if and only if every group
in $\mathcal L$ that contains $2$ and $2r$ contains $1$, $r$ or $1+r$.
\end{proposition}

For $\Lambda$ containing $2$ and $2r$, the three tests say that the classes of
$2$
and $2r$ are linearly dependent in $\Lambda/2\Lambda$ over $\mathbb F_2$: true
for
real $r$, as $\Lambda\cap\R$ is cyclic, and false for $2\Z+2r\Z$ if $r$ is
nonreal.

\section{The lattice sine and its zeros}\label{sec:zeros}

We now describe the zeros of $F$, first at $x=\pm i$ and then for all other
$x$; how $F$ changes under translation by its zeros; and how it is related to
classical functions.
None of this is needed for the definitions of the real line
in Section~\ref{sec:defining}, and the numbered results of later sections use
only Propositions~\ref{prop:cyclic} and~\ref{prop:p}, which follow directly
from Section~\ref{sec:defining}. The rest relates $F$ to the classical theory.

The periods here are complete elliptic integrals whose parameter
$\kappa^2=(1+ix)/2$ is linear in $x$ (Proposition~\ref{prop:periods}). By
contrast, the classical integrals for the periods of
$\sigma$ have the roots of a cubic both as limits and in the integrand
\cite[(23.6.34), (23.6.35)]{dlmf}.

\subsection*{The zeros of $F$}

For a discrete subgroup $\Lambda$ of $\C$ let $\Lambda^+$ contain one
element of each pair $\{\lambda,-\lambda\}$ of nonzero elements of
$\Lambda$, and let
$$P_\Lambda(z)=z\prod_{\lambda\in\Lambda^+}
\Bigl(1-\frac{z^2}{\lambda^2}\Bigr)e^{z^2/\lambda^2}.$$
Since $\sum|\lambda|^{-4}$ converges, this is an odd entire function. Its
zeros are simple and form the set $\Lambda$, and $P_\Lambda(z)=z+O(z^5)$.

\begin{proposition}[Canonical product]\label{prop:product}
For every $x\in\C$ we have $F(x,z)=e^{xz^2/6}P_{\Lambda_x}(z)$.
\end{proposition}

\begin{proof}
By the growth bound $F(x,\cdot)$ has order at most two, and its zeros are
simple. So by Hadamard factorization, oddness and $F_z(x,0)=1$, the formula
holds with some factor $e^{cz^2}$ in place of $e^{xz^2/6}$. The coefficient
of $z^3$ gives $c=x/6$.
\end{proof}

\begin{proposition}[The cyclic case]\label{prop:cyclic}
On the lines $x=\pm i$,
$$F(\pm i,z)=e^{\pm i\pi/4}\sin(e^{\mp i\pi/4}z),\qquad
G(\pm i,z)=\cos(e^{\mp i\pi/4}z),\qquad
\Lambda_{\pm i}=\pi e^{\pm i\pi/4}\Z.$$
\end{proposition}

\begin{proof}
This is the case $t=e^{\mp i\pi/4}$ of the formulas before
Lemma~\ref{lem:unique}.
\end{proof}

For all other $x$ the zeros form a rank-two lattice. We give its periods
by complete elliptic integrals; all square roots and branches are
principal.

\begin{proposition}[Periods]\label{prop:periods}\label{prop:real}
Let $K$ be the complete elliptic integral of the first kind
\cite[(19.2.8)]{dlmf}, let $\kappa(x)=\sqrt{(1+ix)/2}$, and let
$$\gamma(x)=e^{i\pi/4}K(\kappa(x)),\qquad \delta(x)=i\gamma(-x),\qquad
\omega(x)=\int_0^\infty\frac{\sqrt2\,ds}{\sqrt{1+(s^2+x)^2}}.$$
We write $\gamma$ and $\delta$ for $\gamma(x)$ and $\delta(x)$. Unless
$x=it$ with $t$ real and $|t|\ge1$,
$$\Lambda_x=(\gamma-\delta)\Z+(\gamma+\delta)\Z,$$
and if $|\operatorname{Im}x|<1$, then these generators are $\omega(x)$ and
$i\omega(-x)$. For real $x$, $\omega(x)$ is the smallest positive zero of
$F(x,\cdot)$, or the \emph{real period} of the lattice $\Lambda_x$.
On the rays $x=it$ with $|t|>1$, the formula for $\Lambda_x$ holds with either
one-sided limit of $\delta$ or of $\gamma$; the lattice, but not the basis,
is independent of the choice. So $\Lambda_x$ is a rank-two lattice for
$x\ne\pm i$.
\end{proposition}

Equivalently, $\Lambda_x$ consists of the numbers $m\gamma+n\delta$
with $m\equiv n\pmod2$. The others are the zeros of
$G(x,\cdot)$.

\begin{proof}
\emph{The segment between $-i$ and $i$.} Let $x=it$ with $-1<t<1$, so that
$\kappa=\kappa(x)$ and $\kappa(-x)$ are complementary moduli in $(0,1)$. With
$w=2e^{-i\pi/4}z$, we claim that
$$u=e^{i\pi/4}\,\frac{\operatorname{sn}(w,\kappa)}{1+\operatorname{cn}(w,\kappa)}.$$
Let $v=\operatorname{sn}/(1+\operatorname{cn})$, so that
$\operatorname{sn}=2v/(1+v^2)$. Then
$2v'=2\operatorname{dn}/(1+\operatorname{cn})=(1+v^2)\operatorname{dn}$, so
$(2v')^2=(1+v^2)^2-4\kappa^2v^2=1-2ixv^2+v^4$. This is the quartic for
$u=e^{i\pi/4}v$, and the claim follows from Lemma~\ref{lem:unique}. The zeros
of $\operatorname{sn}$ are $w=2mK(\kappa)+2niK(\kappa(-x))$, where
$\operatorname{cn}=(-1)^{m+n}$ \cite[Tables~22.4.2, 22.4.3]{dlmf}. So $u$ has
zeros at $z=m\gamma+n\delta$ for $m\equiv n\pmod2$ and poles for
$m\not\equiv n$, and no others. These are the zeros of $F(x,\cdot)$ and
$G(x,\cdot)$.

\emph{Continuation.} As functions of $x$, $\gamma$ and $\delta$ continue
analytically along every path in $\C\setminus\{\pm i\}$, and we show that the
formula for $\Lambda_x$ persists along paths that start on the segment. This
covers the principal values and the one-sided limits. By the identity
theorem, $F(x,m\gamma+n\delta)=0$ for $m\equiv n\pmod2$, and
$G(x,\gamma)=0$, so $\gamma\ne0$. The function $\delta/\gamma$ is not
constant, since it tends to $\infty$ as $x\to i$. If it were real at some point,
then by the open mapping theorem it would be
real and irrational at a nearby one, and there the zeros $m\gamma+n\delta$ of
$F(x,\cdot)$ would accumulate at $0$. So $\gamma-\delta$ and
$\gamma+\delta$ generate a rank-two lattice $\Lambda'$. Locally in $x$ there is
$c>0$ with
$|m\gamma+n\delta|\ge c(|m|+|n|)$ for all $m,n\in\Z$, so the product
$P_{\Lambda'}(z)$ converges locally uniformly in $x$ and $z$, and
$e^{xz^2/6}P_{\Lambda'}(z)$ is holomorphic in $x$. By
Proposition~\ref{prop:product} it equals $F(x,z)$ on the segment, hence along
the path, and $\Lambda_x=\Lambda'$. Also $u(z+\gamma)u(z)=-i$ on the segment,
since $\operatorname{sn}$ and $\operatorname{cn}$ change sign under
$w\mapsto w+2K(\kappa)$, and this persists as well, which gives the zeros of
$G(x,\cdot)$.

\emph{The integral for} $\omega$. Let $x$ be real, $\omega=\omega(x)$,
and let $s(z)$ be the solution of
$$s'=\sqrt{(1+(s^2+x)^2)/2},\qquad s(0)=0.$$
It increases from $0$ to $\infty$ on $(0,\omega)$. Since $s''=s(s^2+x)$, the
quotient $s/s'$ satisfies the quartic for $u$, so $u=s/s'$. Thus $u$ is
positive on $(0,\omega)$ and $u(\omega)=0$, which gives
$\Lambda_x\cap\R=\omega\Z$. The symmetry gives
$\Lambda_x\cap i\R=i\omega(-x)\Z$. As $\kappa(-x)=\overline{\kappa(x)}$, we have
$\delta=-\bar\gamma$, so $\gamma-\delta$ is real and
$\gamma+\delta$ is imaginary. These form a basis of $\Lambda_x$, so they
are $\pm\omega$ and $\pm i\omega(-x)$, with the signs $+$ at $x=0$, where
$\gamma=e^{i\pi/4}K(1/\sqrt2)$, and so by
continuity for all real $x$. If $|\operatorname{Im}x|<1$, then the real part
of $1+(s^2+x)^2$ is at least $1-(\operatorname{Im}x)^2>0$, so $\omega$ is
holomorphic there, and the two identities follow by continuation.
\end{proof}

So $\Lambda_x$ is rectangular for real $x$, and rhombic for $x$ between $-i$
and $i$, where $\gamma$ and $\delta$ are orthogonal and the two generators
have equal length.

As $x\to i$, we have $\gamma\to\frac12\pi e^{i\pi/4}$, while
$\delta\to\infty$ and $\operatorname{Im}(\delta/\gamma)\to\infty$
\cite[(19.12.1)]{dlmf}. So both generators
diverge, but the multiples of their sum $2\gamma$ tend to the zeros of
$F(i,\cdot)$. As $x\to-i$, the multiples of their difference $2\delta$ tend to
those of $F(-i,\cdot)$. All other zeros
leave every bounded set,
as in Figure~\ref{fig:lattices}, since $|m\gamma+n\delta|\ge|n|\,|\gamma|
\operatorname{Im}(\delta/\gamma)$ for real $m,n$, and by symmetry as $x\to-i$.

For real $x$ we have
$\omega(x)=\pi/M(\sqrt{r+x},\sqrt{2r})\approx2\pi/(\sqrt{r+x}+\sqrt{2r})$,
where $r=\sqrt{1+x^2}$ and $M$ is the arithmetic-geometric mean
\cite[(19.8.4)]{dlmf}. The approximation is close for $x\ge0$, while
$\omega(x)\sim\sqrt{2/|x|}\,\log(8|x|)$ as $x\to-\infty$.

\subsection*{Translation by zeros}

Translating $z$ by a zero of $F(x,\cdot)$ multiplies $F$ by an exponential
function of $z$. This gives the values of $F$ on the dotted curves in
Figure~\ref{fig:curves}, leads to a function $p$ with $\Lambda_x$ as its group
of periods, and shows how fast $F(0,\cdot)$ grows.

\begin{proposition}[Translation]\label{lem:translation}
Let $x\in\C$ and $\lambda\in\Lambda_x$. There is a constant $\theta$ such
that, with the sign $+$ if $\lambda/2\in\Lambda_x$ and $-$ otherwise,
$$F(x,z+\lambda)=\pm\exp\bigl(\theta(z+\lambda/2)\bigr)F(x,z),
\qquad F(x,z+\lambda)=\exp(2\theta z)\,F(x,z-\lambda).$$
\end{proposition}

\begin{proof}
Let $f=F(x,\cdot)$. By Hadamard factorization, $f(z+\lambda)$ and $f(z)$,
which have order at most two and the same zeros, are the same canonical
product times exponentials of polynomials of degree at most two. So
$H(z)=f(z+\lambda)/f(z)$ is the exponential of such a polynomial. As $f$ is odd,
$H(z)H(-z-\lambda)=1$.
So the polynomial has no term in $z^2$, and
$H(z)=C\exp(\theta(z+\lambda/2))$ with $C=H(-\lambda/2)$. If
$\lambda/2\notin\Lambda_x$, then $C=f(\lambda/2)/f(-\lambda/2)=-1$.
Otherwise $C=f'(\lambda/2)/f'(-\lambda/2)=1$, since $f'$ is even. This
gives the first identity, and the second follows from
$f(z+\lambda)/f(z-\lambda)=H(z)H(z-\lambda)=\exp(2\theta z)$.
\end{proof}

For real $x$, let $\omega=\omega(x)$. The proposition with
$\lambda=\omega$, where $\omega/2\notin\Lambda_x$, gives
$F(x,z+\omega)=-\exp(\theta(z+\omega/2))F(x,z)$, where
$\theta=2F_z(x,\omega/2)/F(x,\omega/2)$. At $z=(n-\frac12)\omega$ this
gives
\begin{equation*}
F\bigl(x,(n+\tfrac12)\omega\bigr)
=-\exp(n\theta\omega)\,F\bigl(x,(n-\tfrac12)\omega\bigr).
\tag{step formula}
\end{equation*}
Thus the signs alternate from one dotted curve to the next, and
$\log|F|$ at $z=(n+\frac12)\omega$ is a quadratic function of $n$.
The dotted curves in Figure~\ref{fig:curves} are the real points where
$F(x,2z)=0$ but $F(x,z)\ne0$, the distinction used in the parity
argument of Theorem~\ref{thm:parity}. Appendix~\ref{app:code} computes
their values from the step formula, one curve at a time, with $\omega$ from
Proposition~\ref{prop:real} and $F(x,\omega/2)$ and $F_z(x,\omega/2)$
from the recurrence for $f_k$.

\begin{proposition}[The function $p$]\label{prop:p}
The meromorphic function $p=u^{-2}=G^2/F^2=x-(\log F)_{zz}$ satisfies
\begin{equation*}
(p')^2=4p(p^2-2xp-1).
\tag{cubic for $p$}
\end{equation*}
For every $x\in\C$, it has double poles exactly on $\Lambda_x$, and
$\Lambda_x$ is its group of periods.
\end{proposition}

\begin{proof}
The last form of $p$ is the identity for $F$, and the cubic follows from the
quartic for $u$. The poles are the zeros of $F$, and $p$ is periodic under
$\Lambda_x$ by Proposition~\ref{prop:group}. Conversely, a period takes the
pole at $0$ to another pole, so it lies in $\Lambda_x$.
\end{proof}

The term $x$ in $p=x-(\log F)_{zz}$ puts a root of the cubic at $0$. The other
two are $x\pm\sqrt{1+x^2}$, so there is a repeated root exactly when
$x=\pm i$.

Let $h=F(0,\cdot)$, the lattice sine of the square lattice
$\Lambda_0=\varpi\Z+i\varpi\Z$, where $\varpi=\omega(0)\approx2.622$ is the
lemniscate constant. The symmetry
$h(iz)=ih(z)$ gives $\theta(i\lambda)=-i\theta(\lambda)$ for the constant
$\theta(\lambda)$ of Proposition~\ref{lem:translation}. As
$h=\sigma(\cdot;4,0)$ (Proposition~\ref{prop:sigma}), Legendre's relation
\cite[(23.2.14)]{dlmf} then gives $\theta(\lambda)=\pi\bar\lambda/\varpi^2$.
Hence
\begin{equation*}
|h(z)|\exp\Bigl(-\frac{\pi|z|^2}{2\varpi^2}\Bigr)
\text{ is periodic under }\Lambda_0,\qquad
\frac{h(z+\varpi)}{h(z-\varpi)}=e^{2\pi z/\varpi}.
\tag{square case}
\end{equation*}

\begin{remark}[Transcendence degree]\label{rem:degree}
The degree in Corollary~\ref{cor:diffalg} is exactly three, because $F$,
$F_z$ and $F_{zz}$ are algebraically independent over $\C(x,z)$. Suppose
there were a relation. After clearing denominators and dividing by a power of
$x$, we could restrict it to $x=0$ and obtain a relation for $h$, $h'$ and
$h''$ over $\C(z)$. With $\ell=h'/h$ and $h''=h(\ell^2-p)$, it would become
$$\sum_kP_k(z,\ell,p)h^k=0,$$
where the $P_k$ are polynomials, not all zero.

Let $k$ be the largest index with $P_k\ne0$, and let $z_0$ be a point where
$h\ne0$ and $P_k(\cdot,\cdot,p(z_0))\ne0$. From $z_0$ to $z_0+\lambda$ with
$\lambda\in\Lambda_0$, $p$ does not change, $z$ and $\ell$ increase by
$\lambda$ and $\pi\bar\lambda/\varpi^2$, and $|h|$ grows like
$\exp(\pi|z|^2/(2\varpi^2))$. As the term with $h^k$ would otherwise dominate,
the values of $P_k$ at $z_0+\lambda$ tend to $0$ as $|\lambda|\to\infty$. But
these values are given by a nonzero polynomial in $\lambda$ and
$\bar\lambda$, a contradiction.
\end{remark}

\subsection*{Comparison with classical functions}

As $\sigma$ is classically studied through $\wp=-(\log\sigma)''$, we compare $F$
with $\sigma$ through $p$. The equation $p_{zz}=6p^2-8xp-2$ is equivalent to
\begin{equation*}
FF_{zzzz}-4F_zF_{zzz}+3F_{zz}^2=2(1+x^2)F^2+4x(FF_{zz}-F_z^2).
\tag{fourth-order ODE}
\end{equation*}
In the same way, $\wp''=6\wp^2-\frac12g_2$ gives an equation for $\sigma$ with
the same left side and $\frac12g_2\sigma^2$ on the right; the
additional term here comes from the Gaussian factor in
Proposition~\ref{prop:sigma}.

\begin{proposition}[Relation to $\sigma$]\label{prop:sigma}
The functions $F$ and $\sigma$ determine each other.
\begin{enumerate}
\item[(a)] Let $\varepsilon=-2x/3$, $g_2=12\varepsilon^2+4$ and
$g_3=-8\varepsilon^3-4\varepsilon$. Then
$$F(x,z)=\exp(xz^2/6)\,\sigma(z;g_2,g_3),$$
and $p=\wp(z;g_2,g_3)-\varepsilon$ for $x\ne\pm i$.
\item[(b)] Let $\varepsilon$ be a simple root of
$4\varepsilon^3=g_2\varepsilon+g_3$, let
$\alpha^4=\frac14g_2-3\varepsilon^2$, and let
$x=-3\varepsilon/(2\alpha^2)$. Then
$$\sigma(z;g_2,g_3)=\alpha^{-1}\exp(\varepsilon z^2/4)\,F(x,\alpha z).$$
There is such an $\varepsilon$ unless $g_2=g_3=0$, when $\sigma=z$.
\end{enumerate}
\end{proposition}

\begin{proof}
In (a), $w=p+\varepsilon$ satisfies $(w')^2=4w^3-g_2w-g_3$ and
$w=z^{-2}+O(z^2)$, and $g_2^3-27g_3^2=64(1+x^2)$. For $x\ne\pm i$ we have
$w=\wp$, and its lattice of periods is $\Lambda_x$. As $\sigma$ is the
canonical product over this lattice, the formula is
Proposition~\ref{prop:product}. The cases $x=\pm i$ follow by continuity, since
$\sigma$
is entire in all three variables (Remark~\ref{rem:sigma}).
In (b), $\alpha\ne0$ since $\varepsilon$ is a simple root, and the
definitions give $g_2=12\varepsilon^2+4\alpha^4$ and
$g_3=4\varepsilon^3-g_2\varepsilon=-8\varepsilon^3-4\alpha^4\varepsilon$. As
$-2x/3=\varepsilon/\alpha^2$, part (a) associates with this $x$ the
invariants $\alpha^{-4}g_2$ and $\alpha^{-6}g_3$. The formula follows from
$\sigma(\alpha z;\alpha^{-4}g_2,\alpha^{-6}g_3)
=\alpha\,\sigma(z;g_2,g_3)$.
\end{proof}

The classical invariant of $\Lambda_x$ up to scaling is
$$\frac{j}{1728}=\frac{g_2^3}{g_2^3-27g_3^2}
=\frac{(4x^2+3)^3}{27(1+x^2)}.$$
So $\Lambda_x$ is similar to $\Z+\tau\Z$ exactly when
$(4x^2+3)^3=27(1+x^2)J(\tau)$, where $J=j/1728$ is Klein's invariant. This
sextic has no root $\pm i$, so it recovers Proposition~\ref{prop:lattice}
with $x$ algebraic over $J(\tau)$; a general lattice occurs for six values
of $x$, from three choices of $\varepsilon$ and two of $\alpha^2$.
The lattice is rectangular if $j\ge1728$, rhombic if $j\le1728$, and
neither if $j$ is not real (see \cite[\S23.5]{dlmf}). In the left panel of
Figure~\ref{fig:lattices}, the value $x\approx-0.0726+i$ is chosen so that
$(4x^2+3)^3/(1+x^2)$, and hence $j$, is real.
There $j\approx 649$, so the lattice is rhombic.

\begin{remark}[Gauss and Weierstrass]\label{rem:gauss}
The lattice sine and lattice cosine are Weierstrass's functions $Al_1$
and $Al$, up to elementary factors. Let $\rho$ satisfy
$2x=\rho^2-\rho^{-2}$, and let $k^2=-\rho^{-4}$. The function
$u=F/G$ is $\rho^{-1}\operatorname{sn}(\rho z;k)$ (see
\cite[(22.13.1)]{dlmf}), and
$$F(x,z)=\rho^{-1}e^{xz^2/2}Al_1(\rho z;k),\qquad
G(x,z)=e^{xz^2/2}Al(\rho z;k).$$
Here $Al_1$ and $Al$ are the entire functions with
$\operatorname{sn}=Al_1/Al$, $Al$ even, $Al(0)=1$ and
$(\log Al)''=-k^2\operatorname{sn}^2$. Weierstrass introduced such
functions in an essay of 1840 and named them after Abel
\cite[p.~925]{bottazzini}.
Gauss had already written $\operatorname{sn}$ as a
quotient $P/Q$ of these entire functions, with $PP''-(P')^2=-Q^2$ and
$QQ''-(Q')^2=-k^2P^2$ (see \cite{matsutani}). These are the identities
for $F$ and $G$: with $q=-xz^2/2$, the product rule for $D$ turns them
into $D(e^qF)=(e^qG)^2$ and $D(e^qG)=-(e^qF)^2$, which become Gauss's
equations for $P=Al_1$ and $Q=Al$ with $t=\rho z$.
\end{remark}

\begin{remark}[Theta functions and the heat equation]\label{rem:heat}
The PDE for $F$ is a form of the heat equation. Away from $x=\pm i$, let
$\eta(x)$
be a local solution without zeros of $((1+x^2)\eta_x)_x+\frac14\eta=0$, such
as $\gamma$ or $\delta$, and let $\xi(x)$ satisfy
$\xi_x=1/(4(1+x^2)\eta^2)$. Then, with $w=z/\eta$,
the PDE for $F$, and likewise that for $G$, says that
$$F(x,z)=(1+x^2)^{-1/8}\eta^{-1/2}
\exp\Bigl(-(1+x^2)\frac{\eta_x}{\eta}z^2\Bigr)\,v(\xi,w)
\qquad\text{with}\quad v_\xi=v_{ww}.$$
Indeed $K(\kappa)=\frac\pi2\,{}_2F_1(\frac12,\frac12;1;\kappa^2)$
\cite[(19.5.1)]{dlmf} satisfies the hypergeometric equation
\cite[(15.10.1)]{dlmf} in $\kappa^2$, which becomes the equation for $\eta$
when $\kappa^2=(1+ix)/2$; and $\delta$ is a solution too,
as the equation for $\eta$ is unchanged by
$x\mapsto-x$.

For $\eta=\gamma$, the function $v$ is a constant multiple of Jacobi's
$\theta_1(\pi w/2\,|\,\tau)$ \cite[(20.2.1)]{dlmf}, where
$\tau=\frac12(1+\delta/\gamma)$. Indeed they have the same zeros $w$, so by
Hadamard factorization and oddness their ratio is $\exp(a+bw^2)$ with $a$ and
$b$ depending only on $x$. Both satisfy the heat equation, since
$d\tau/d\xi=\pi i$ by Legendre's relation \cite[(19.7.1)]{dlmf}. Substituting
$v=e^{a+bw^2}\theta_1$ in $v_\xi=v_{ww}$ gives
$$(a_\xi+b_\xi w^2-2b-4b^2w^2)\,\theta_1=4bw\,(\theta_1)_w.$$
At a zero $w\ne0$ of $\theta_1$, which is simple, this gives $b=0$, and then
$a_\xi=0$.
\end{remark}

\begin{remark}[$\sigma$ in three variables]\label{rem:sigma}
As a function of three variables, $\sigma$ is entire, as follows from its
Taylor coefficients \cite[(23.9.7)]{dlmf} (see
\cite[Appendix~A]{smirnov}), and it satisfies
$$\sigma_{zz}=12g_3\sigma_{g_2}+\tfrac23g_2^2\sigma_{g_3}
-\tfrac1{12}g_2z^2\sigma,\qquad
z\sigma_z=4g_2\sigma_{g_2}+6g_3\sigma_{g_3}+\sigma.$$
For fixed $g_2,g_3$ its zeros form a discrete subgroup of $\C$, and every
rank-two lattice occurs. So Theorems~\ref{thm:approx}
and~\ref{thm:parity} remain true, with the same proofs, after replacing
$F(x,\mu t)$ by $\sigma(t;g_2,g_3)$ for each $t$ that occurs, the quantifiers
over $x$ and $\mu$ by quantifiers over $g_2$ and $g_3$, and $\mu(m+rn)=0$ by
$m+rn=0$. No $\mu$ is needed, because $g_2$ and $g_3$ also
set the scale.

On the family of Proposition~\ref{prop:sigma}(a), the function
$\Sigma(x,z)=\sigma(z;g_2,g_3)$ satisfies
$$\Sigma_{zz}=(1+x^2)\bigl(4\Sigma_x-\tfrac49z^2\Sigma\bigr)
+\bigl(\tfrac23x+\tfrac19z^2\bigr)\Sigma-\tfrac23xz\,\Sigma_z.$$
Multiplying $\Sigma$ by $\exp(xz^2/6)$ removes the $\Sigma_z$ term and gives the
simpler PDE for $F$.
\end{remark}

\section{Interdefinability and quantifier complexity}\label{sec:logic}

The zero set of $F$ defines the integers as well as the real line.

\begin{theorem}[Definition of integers]\label{thm:integers}
For every $r\in\C$,
\begin{flalign*}
\qquad r\in\Z\iff{}&\forall x,\mu\in\C\;
\bigl(F(x,\mu)=0\Rightarrow F(x,r\mu)=0\bigr).&&
\end{flalign*}
\end{theorem}

\begin{proof}
If $r\in\Z$, the implication holds because each $\Lambda_x$ is a group.
Conversely, by Proposition~\ref{prop:lattice} the implication forces
$r$ to lie in every rank-two lattice containing $1$. In particular,
$r\in(\Z+i\Z)\cap(\Z+i\sqrt2\Z)=\Z$.
\end{proof}

\begin{theorem}[Interdefinability]\label{thm:interdef}
Let $Z_F=\{(x,z)\in\C^2:F(x,z)=0\}$. The structures
$$(\C;+,\cdot,F),\quad(\C;+,\cdot,Z_F),\quad(\C;+,\cdot,\R,\Z),\quad
(\C;+,\cdot,\exp,\R)$$
are interdefinable without parameters.
\end{theorem}

\begin{proof}
Theorems~\ref{thm:parity} and~\ref{thm:integers} define $\R$ and $\Z$
from $Z_F$, which is definable from $F$. Exponentiation defines $\Z$,
since $r\in\Z$ if and only if
$\forall t\in\C\;(e^t=1\Rightarrow e^{rt}=1)$. It remains to define $F$
and $\exp$ in $(\C;+,\cdot,\R,\Z)$.

Both functions are locally uniform limits of computable sequences of
polynomials with rational coefficients: the partial sums given by the
recurrence for $f_k$, and $(1+t/n)^n$. Computable relations on the integers are
definable in $(\Z;+,\cdot)$. So the
values of these polynomials at arguments in $\Q+\iota\Q$, where $\iota^2=-1$,
are definable uniformly in the index. Distances are definable using
$|s+\iota t|^2=s^2+t^2$ for real $s,t$, so convergence of a definable sequence
to a given limit is expressible. Hence the limits are definable at arguments in
$\Q+\iota\Q$, and the closure of the resulting graph is the
graph of the function. Both choices of $\iota$ give the same graph,
because the polynomials have rational coefficients, so no parameter is
needed.
\end{proof}

\begin{corollary}[Definability from $\exp$]\label{cor:zilber}
The function $F$ is definable in the complex exponential field if and
only if $\R$ is, and likewise for $Z_F$, whether or not parameters are
allowed. In particular, if the complex exponential field is
quasiminimal, then neither $F$ nor $Z_F$ is definable there.
\end{corollary}

\begin{corollary}[Projective sets]
The subsets of $\C^n$ definable with parameters in $(\C;+,\cdot,F)$ are
exactly the projective subsets of $\R^{2n}$.
\end{corollary}

\begin{proof}
The structure $(\C;+,\cdot,\R,\Z)$ is interdefinable with
$(\R;+,\cdot,\Z)$ under the identification of $\C$ with $\R^2$, and the
sets definable with parameters in the latter are the projective sets
\cite[Section~37]{kechris}.
\end{proof}

Theorem~\ref{thm:interdef} says nothing about the form of the
definitions. The values of $F$, and not only its zeros, define complex
exponentiation by an explicit term. This uses only $x=\pm i$, where the
zeros form a cyclic group.

\begin{proposition}[Exponentiation]\label{prop:exp}
Let $16c^4=-1$ and $\iota=4c^2$, so that $\iota^2=-1$. Then for every
$w\in\C$
$$e^w=1-2\iota c\,F(-\iota,2cw)-2\iota\,F(-\iota,cw)^2.$$
So exponentiation is given by a term with the parameter $c$. As the
choice of $c$ does not matter, exponentiation is definable without parameters,
either existentially (for some such $c$) or
universally (for all such $c$).
\end{proposition}

\begin{proof}
By the formulas before Lemma~\ref{lem:unique},
$F(-\iota,z)=\sin(2cz)/(2c)$. Since $\sin(\iota w)=\iota\sinh w$,
$$F(-\iota,2cw)=\frac{\iota\sinh w}{2c},\qquad
F(-\iota,cw)^2=\frac{(\iota\sinh(w/2))^2}{4c^2}=\iota\sinh^2(w/2).$$
So the right side of the formula is $1+\sinh w+2\sinh^2(w/2)=e^w$.
\end{proof}

\begin{corollary}[Rationals and integers]\label{cor:qz}
The sets $\Q$ and $\Z$ are existentially definable in $(\C;+,\cdot,F)$
without parameters. The existential theory of this structure is
undecidable.
\end{corollary}

\begin{proof}
By Proposition~\ref{prop:cyclic}, if $x^2=-1$, then the zeros of
$F(x,\cdot)$ form a group $\lambda\Z$ with $\lambda\ne0$. Hence
$$r\in\Q\iff\exists x,\mu\in\C\;\bigl(x^2=-1\,\land\,\mu\ne0\,\land\,
F(x,\mu)=0\,\land\,F(x,r\mu)=0\bigr),$$
since $\mu=m\lambda$ and $r\mu=n\lambda$ give $r=n/m$. This definition
uses only the zero set of $F$. We claim that
$$r\in\Z\iff r\in\Q\,\land\,\exists w\in\C\;
(e^w=2\,\land\,e^{rw}\in\Q).$$
If $r\in\Z$, the condition holds with $w=\log2$. Conversely, if $r$ is
rational and $e^w=2$, then $|e^{rw}|=2^r$, and this is rational only if
$r\in\Z$. By Proposition~\ref{prop:exp} the definition of $\Z$ is
existential, so Matiyasevich's theorem \cite{matiyasevich} gives the
undecidability.
\end{proof}

Without the condition $x^2=-1$, the formula for $\Q$ in this proof defines
$\Q\cup(\C\setminus\R)$, since $1$ and $r$ lie in the lattice $\Z+r\Z$ if $r$
is nonreal, but in no discrete group if $r$ is real and irrational. So
$$r\in\R\setminus\Q\iff\forall x,\mu\in\C\;\bigl(\mu=0\,\lor\,
F(x,\mu)\ne0\,\lor\,F(x,r\mu)\ne0\bigr).$$

The definition of $\Z$ uses values of $F$ through $\exp$. By a recent preprint
\cite{bb26}, $\Z$ is existentially definable in the field $\Q$, and hence also
from the zero set of $F$.

By Proposition~\ref{prop:sigma}, the zero sets of $F$ and $\sigma$ are
existentially definable from each other without parameters, and so are the
functions themselves with $\exp$ adjoined.

\begin{proposition}[Existential definitions]\label{prop:existential}
Every subset of $\C$ that is existentially definable with parameters in
an expansion of the complex field by entire functions, of any finite
arities, is the union of an open set and a countable set. In particular,
$\R$ is not existentially definable in any such expansion.
\end{proposition}

\begin{proof}
By disjunctive normal form, the set is a finite union of projections of
sets given by finitely many entire equations and inequations. The
equations define a complex analytic set, and the inequations pick out an
open subset of it. Separating regular and singular loci successively
decomposes this subset into countably many connected complex manifolds.
On each of these the projection to $\C$ is holomorphic, so it is
constant or open.
\end{proof}

\begin{corollary}[Rationals not universal]\label{cor:rationals}
The set $\Q$ is not universally definable, even with parameters, in any
expansion of the complex field by entire functions.
\end{corollary}

\begin{proof}
Otherwise $\C\setminus\Q$ would be the union of an open set and a
countable set. The open set would contain no real number, since every
neighborhood of a real number contains rationals. Thus the countable set
would contain $\R\setminus\Q$, a contradiction.
\end{proof}

\begin{proposition}[Unary zero sets]\label{prop:unary}
The expansion of the complex field by the zero sets of any family of
unary entire functions is quasiminimal.
\end{proposition}

\begin{proof}
A formula mentions finitely many of these zero sets, each of which is
countable or equal to $\C$. Let $K$ be the algebraic closure in $\C$ of
the field generated by the countable ones and the parameters of the
formula. It is countable. Every automorphism of $\C$ over $K$ preserves
the zero sets mentioned, and these automorphisms act transitively on
$\C\setminus K$. Thus the formula holds everywhere on $\C\setminus K$ or
nowhere on it.
\end{proof}

\section{Terms in Liouvillian functions}\label{sec:terms}

The previous section leaves open whether $F$ is definable from
$\exp$. We show that no term gives it, in a strong sense.
Results about terms in $\exp$ alone miss other entire functions that
$\exp$ defines, including many Mittag-Leffler functions, such as
$E_{2,2}(-t)=\sin\sqrt t/\sqrt t$; our result covers all of these
Mittag-Leffler functions, and all Liouvillian entire functions of one
variable.

A differential field extension of $K$ is \emph{Liouvillian} if it is the
last member of a finite tower that starts with $K$ and in which each
field is generated over the preceding one, $K_j$, by an element $\alpha$
that is algebraic over $K_j$ or satisfies $\alpha'\in K_j$ or
$\alpha'/\alpha\in K_j$. It may have new constants. A meromorphic
function $f$ on a disk is \emph{Liouvillian} if the differential field
$\C(z)\langle f\rangle$ that it generates over $\C(z)$ embeds over
$\C(z)$ in a Liouvillian extension of $\C(z)$. If $f$ is entire, this
does not depend on the disk, by the identity theorem.

\begin{proposition}[Non-Liouvillian fibers]\label{prop:liouville}
The function $F(x,\cdot)$ is Liouvillian if and only if $x=\pm i$.
\end{proposition}

\begin{proof}
If $x=\pm i$, then $F(x,\cdot)$ is a rescaled sine, by
Proposition~\ref{prop:cyclic}. Let $x\ne\pm i$. If $F(x,\cdot)$ were
Liouvillian, then so would be $p=x-(F_z/F)_z$. Since
$z'=1$, the field $\C(z)\langle p\rangle$ would embed in a Liouvillian
extension of $\C$. By the cubic for $p$, the function $p$
is a nonconstant solution of
$(y')^2=P(y)$, where $P(y)=4y(y^2-2xy-1)$ has constant coefficients and
distinct roots. But such an equation has no nonconstant solution in a
Liouvillian extension of $\C$ when $P$ has degree at least three and no
repeated roots \cite[Proposition~3.2]{srinivasan}; for cubics this goes
back to Rosenlicht.
\end{proof}

\begin{lemma}[Closure]\label{lem:closure}
Liouvillian functions have the following closure properties.
\begin{enumerate}
\item[(a)] Any finitely many Liouvillian functions on a disk generate a
differential field that embeds over $\C(z)$ in a single Liouvillian
extension of $\C(z)$. In particular, their sums, products and quotients
are Liouvillian.
\item[(b)] Let $\varphi$ be a Liouvillian function on a disk $D$, and let
$g$ be a nonconstant Liouvillian function that is holomorphic on a disk
and maps it into $D$. Then $\varphi\circ g$ is Liouvillian.
\end{enumerate}
\end{lemma}

\begin{proof}
We use amalgamation. If a differential field $K$ of characteristic zero
is contained in $L$ and in $M$, then some differential field contains
copies of $L$ and $M$ that agree on $K$: the field of fractions of
$L\otimes_KM$ modulo a minimal prime ideal, which is a differential
ideal since the ring contains $\Q$.

For (a), let $f_1,\dots,f_m$ be the functions, and let $E_i$ be a
Liouvillian extension of $\C(z)$ containing $\C(z)\langle f_i\rangle$.
Starting with $\C(z)\langle f_1,\dots,f_m\rangle$, we amalgamate
successively with $E_i$ over $\C(z)\langle f_i\rangle$. In the resulting
field, the subfield generated by $E_1,\dots,E_m$ is a Liouvillian
extension of $\C(z)$ and contains every $f_i$.

For (b), as in (a), there is a
differential field $M$ that contains $\C(z)\langle g,\varphi(g)\rangle$
and a Liouvillian extension $E$ of $\C(z)$ with $g\in E$. For the
derivation $\delta=(1/g')\,d/dz$ on $M$, the differential field generated
by $\varphi(g)$ over $\C(g)$ is isomorphic to
$\C(z)\langle\varphi\rangle$, with $g$ corresponding to $z$. The latter
is contained in a tower with successive generators
$\alpha_1,\dots,\alpha_n$. Amalgamating this tower with $(M,\delta)$, we
obtain a field in which $E(\alpha_1,\dots,\alpha_n)$ contains
$\varphi(g)$ and is Liouvillian over $E$ for $\delta$. It is then
Liouvillian for $d/dz=g'\delta$, since $g'\in E$.
\end{proof}

The next lemma lets Theorem~\ref{thm:terms} cover further
functions definable in the complex exponential field, such as
$E_{2,2}(-t)=\sin\sqrt t/\sqrt t$. This function is definable because
$\sin w/w$ takes the same value at both square roots $w$ of $t$, even
though this definition is not a term in $\exp$.

\begin{lemma}[Mittag-Leffler functions]\label{lem:ml}
For positive rational $\alpha$ and every $\beta\in\C$, the function
$E_{\alpha,\beta}(t)=\sum_{k\ge0}t^k/\Gamma(\alpha k+\beta)$ is
Liouvillian.
\end{lemma}

\begin{proof}
The function $E=E_{1,\beta}$ satisfies the linear equation
$tE'(t)=(t+1-\beta)E(t)+1/\Gamma(\beta-1)$. For positive integers $p$ and $q$,
$$E_{p,\beta}(w^p)=\frac1p\sum_{\zeta^p=1}E_{1,\beta}(\zeta w),\qquad
E_{p/q,\beta}(t)=\sum_{j=0}^{q-1}t^jE_{p,\beta+pj/q}(t^q),$$
and Lemma~\ref{lem:closure} applies, with $w=t^{1/p}$ on a disk that
avoids $0$.
\end{proof}

For integral $\beta$, $E_{1,\beta}$ is a rational function of $t$ and $e^t$,
with the singularity at $0$ removed. The first formula in the proof then
defines $E_{\alpha,\beta}$ in the complex exponential field for every
positive integer $\alpha$, since its right side does not depend on the
choice of $w$ with $w^\alpha=t$.

By a \emph{Liouvillian term} in $x,z$ we mean an entire function built
from $x$, $z$ and complex constants by addition, multiplication, division
when the denominator is not identically zero and the quotient is entire,
and application of Liouvillian entire functions of one variable.

\begin{theorem}[Liouvillian terms]\label{thm:terms}
No Liouvillian term in $x,z$ is equal to $F$. More strongly, for
$x\ne\pm i$ the function $F(x,\cdot)$ does not agree on any disk with an
expression built from Liouvillian functions on disks by arithmetic operations
and composition.
\end{theorem}

\begin{proof}
By Lemma~\ref{lem:closure}, such an expression is Liouvillian on a smaller
disk; an inner function that is constant there gives a constant composite. So
the second statement follows from Proposition~\ref{prop:liouville}.

Let $\tau$ be a Liouvillian term. Its finitely many denominators are entire
functions on $\C^2$, none identically zero, so there is a point $(x_0,z_0)$
with $x_0\ne\pm i$ at which none of them vanishes. On a small disk about $z_0$
in the line $x=x_0$, $\tau$ is such an expression, so $\tau\ne F$.
\end{proof}

By Lemma~\ref{lem:ml}, Theorem~\ref{thm:terms} applies to terms built
from $\exp$, the trigonometric functions, the error function and the
Mittag-Leffler functions with rational $\alpha$. In \cite{fra26},
arguments about growth show that the function considered there is not
given by a term in $\exp$ and the functions $E_{1,\beta}$ with $\beta$ a
positive integer, but they do not cover $E_{2,2}$.

\section{Questions}\label{sec:questions}

Theorem~\ref{thm:terms} concerns terms. For arbitrary definitions,
Corollary~\ref{cor:zilber} reduces the question to the real line, which
Zilber's conjecture predicts is not definable.

\begin{question}[Definability of $F$]\label{q:exp}
Is $F$ definable in the complex exponential field?
\end{question}

Koiran asked whether the expansion of $\C$ by all unary entire functions is
quasiminimal (see \cite{kir23}). Proposition~\ref{prop:unary} concerns
zero sets, not the functions themselves. Dembner \cite{dem26} answered the
question negatively, using holomorphic approximation and an
encoding of two entire functions by the even and odd parts of a third.
This leaves the following question.

\begin{question}[A unary function]\label{q:unary}
Is there a differentially algebraic unary entire function $g$ such that
$\R$ is definable in $(\C;+,\cdot,g)$?
\end{question}

One candidate is $h=F(0,\cdot)$, the lattice sine of the square lattice
$\Lambda_0$. It is the sigma function $\sigma(z;4,0)$, and by the fourth-order
ODE in Section~\ref{sec:zeros} it satisfies
$$hh^{(4)}-4h'h^{(3)}+3(h'')^2=2h^2.$$
Its zero set alone does not suffice, by Proposition~\ref{prop:unary}, but
$h$ defines exponentiation quantifier-free with parameters, since with
$\varpi=\omega(0)$
$$e^{2\pi z/\varpi}=\frac{h(z+\varpi)}{h(z-\varpi)}
\qquad\text{for }z\notin\Lambda_0$$
by the square case in Section~\ref{sec:zeros}, and for $z\in\Lambda_0$ we can
replace $z$ by $z+\varpi/2$ and divide by $e^\pi$. Also, $h$
defines $\wp$ and $\wp'$ for the lattice $\Lambda_0$, since
$$\wp(z)=1-\frac{h(z+\varpi/2)\,h(z-\varpi/2)}{h(\varpi/2)^2\,h(z)^2},
\qquad \wp'(z)=-\frac{h(2z)}{h(z)^4}.$$
These follow from \cite[(23.10.3) and (23.10.10)]{dlmf}, with
$\wp(\varpi/2)=1$. If $(\C;+,\cdot,h)$ is quasiminimal, then so is the
complex field expanded by $\exp$ and the exponential map of the elliptic
curve $y^2=4x^3-4x$, an instance of a conjecture of Kirby
\cite[Conjecture~8.2]{kir19} that contains Zilber's.
The function $h$ itself is not Liouvillian, by
Proposition~\ref{prop:liouville}.

Now let $g(z)=h(z)+e^{z^2}$. This function is differentially algebraic, and
its odd and even parts are $h(z)$ and $e^{z^2}$, so it defines $h$ and $\exp$
without parameters. Whether it defines the real line settles one of our two
questions either way. If it does, then it answers
Question~\ref{q:unary}. If it does not, then neither does $\exp$, and $F$ is
not definable in the complex exponential field.

\section*{Acknowledgment}

This paper was written and developed with Claude and ChatGPT.

\appendix
\section{Code for Figure \ref*{fig:curves}}\label{app:code}

This program draws Figure~\ref{fig:curves}, using only the recurrence
for $f_k$, the integral for $\omega(x)$ in Proposition~\ref{prop:real}, and the
step formula after
Proposition~\ref{lem:translation}.

{\footnotesize
\begin{verbatim}
import numpy as np
import matplotlib.pyplot as plt
from numpy.polynomial import Polynomial

# Taylor coefficients: F(x,z) = sum of f[k+1](x) z^(2k+1), from the recurrence for f_k
X, f = Polynomial([0, 1]), [Polynomial([0]), Polynomial([1])]
for k in range(1, 40):
    f.append(((1 + X**2)*(4*f[-1].deriv() - f[-2]) + X*f[-1]) / (2*k*(2*k + 1)))

# The spacing w of the real zeros: the trapezoidal rule in log(s^2) for the integral
x, h = np.linspace(-2, 6.1, 1621), .1
S = np.exp(np.arange(-70, 70, h))[:, None]    # S = s^2
w = h*np.sum(np.sqrt(S/2/(1 + (S + x)**2)), axis=0)

# F and F_z at z = w/2 from the Taylor series, and T = theta*w/ln(10)
F = sum(p(x)*(w/2)**(2*k + 1) for k, p in enumerate(f[1:]))
D = sum((2*k + 1)*p(x)*(w/2)**(2*k) for k, p in enumerate(f[1:]))
log, T = np.log10(F), 2*D*w/(F*np.log(10))

fig, ax = plt.subplots(figsize=(4.45, 4.4))
ax.axhline(0, color='C0', lw=1.4, clip_on=False, zorder=3)
ax.axvline(0, color='0.6', lw=.8, zorder=0)
# The zero curves z = (n+1)w (blue) and the dotted curves z = (n+1/2)w
for n in range(9):
    z = (n + 1/2)*w
    ax.plot(x, (n + 1)*w, 'C0-', x, z, 'k:', lw=1.2)
    log = log + n*T                    # the step formula
    # Label the largest |F| (red), and F near both ends if there is room.
    inside = np.nonzero((-1.6 < x) & (x < 5.7) & (z < 7.6))[0]
    peak, spots = np.argmax(log), [*inside[:1], *inside[-1:]]
    if peak < len(x) - 1:              # an extremum in the range may displace an end
        spots = [peak, *spots[:1 + (peak < inside[-1])]]
    for i in spots:
        j = min(i, inside[-1])         # keep the label in the frame
        text = f'10^{{{round(log[i])}}}'
        if abs(log[i]) < 2.5:
            text = f'{10**log[i]:.{max(int(log[i]) + 1, 2 - (log[i] < 0))}g}'
        ax.text(x[j], z[j], f"${'-'*(n % 2)}{text}$", size=7, ha='center', va='center',
                rotation_mode='anchor', rotation=np.degrees(np.arctan(np.gradient(z, x)[j])),
                color='C3' if i == peak else 'k', bbox=dict(fc='w', ec='none', pad=.6))
ax.set(xlim=(-2, 6.1), ylim=(0, 8), xticks=range(-2, 7, 2), aspect='equal',
       yticks=range(0, 9, 2), xlabel='$x$', ylabel='$z$')
fig.subplots_adjust(left=.11, right=.97, bottom=.11, top=.97)
fig.savefig('lattice_sine_1_real_contours.pdf')
\end{verbatim}
}

\clearpage

\end{document}